\documentclass[11pt]{amsart}

\usepackage[T1]{fontenc}
\usepackage{lmodern}
\usepackage{amsmath,amsthm,amssymb,mathtools}
\usepackage[dvipsnames]{xcolor}
\usepackage[hyphens]{url}
\usepackage[pagebackref,linktocpage=true,colorlinks=true,
linkcolor=NavyBlue,citecolor=BrickRed,urlcolor=RoyalBlue]{hyperref}
\usepackage[msc-links,abbrev]{amsrefs}

\newtheorem{theorem}{Theorem}[section]
\newtheorem{lemma}[theorem]{Lemma}
\newtheorem{proposition}[theorem]{Proposition}
\newtheorem{corollary}[theorem]{Corollary}
\theoremstyle{definition}
\newtheorem{note}[theorem]{Note}

\newcommand{\C}{\mathcal{C}}
\newcommand{\R}{\mathbf{R}}
\newcommand{\Sphere}{\mathbf{S}}
\newcommand{\II}{\mathrm{I\!I}}
\DeclareMathOperator{\Id}{Id}
\DeclareMathOperator{\Ric}{Ric}
\DeclareMathOperator{\Scal}{Scal}
\DeclareMathOperator{\tr}{tr}
\DeclareMathOperator{\diver}{div}

\DeclareMathOperator{\Int}{int}
\DeclareMathOperator{\dist}{dist}
\DeclareMathOperator{\sign}{sign}

\title{Convexity of hypersurfaces in Riemannian manifolds}
\author{Mohammad Ghomi}
\address{School of Mathematics, Georgia Institute of Technology, Atlanta, GA 30332}
\email{ghomi@math.gatech.edu}
\urladdr{https://ghomi.math.gatech.edu}
\date{\today \, (Last Typeset).}


\begin{document}

\begin{abstract}
We show that closed hypersurfaces immersed in simply
connected manifolds of nonpositive curvature, or in small
balls of manifolds of nonnegative curvature, are convex if
their Ricci curvature is suitably bounded below. This
generalizes theorems of Chern--Lashof, Sacksteder, and do Carmo--Warner in spaces of constant curvature. On the other hand we show that semidefiniteness of the second fundamental form does not ensure convexity, answering a 1977 question of Alexander, but that it suffices when the ambient manifold is Einstein. We also show that a lower
bound for scalar curvature ensures mean convexity, which extends a
theorem of Huang--Wu. The proofs employ a maximum principle, formulated via White's
notion of $(m,h)$-sets.
\end{abstract}

\maketitle

\section{Introduction}

Chern--Lashof \cite{chern-lashof1957} showed that closed surfaces with nonnegative Gauss curvature immersed in Euclidean space $\R^3$ are convex, and
Sacksteder \cite{sacksteder1960} extended that result to 
hypersurfaces with nonnegative sectional curvature in
$\R^n$. do Carmo--Warner
\cite{docarmo-warner1970} observed
that Sacksteder's theorem also holds for closed
hypersurfaces $\Gamma$ in hyperbolic space $\mathbf{H}^n$, by a projective transformation, if its
sectional curvature $K_\Gamma\geq -1$. We extend these results to \emph{Cartan--Hadamard manifolds}, i.e., complete simply connected Riemannian manifolds
with nonpositive sectional curvature.

\begin{theorem}\label{thm:ricci}
Let $M^n$, $n\geq3$, be a Cartan--Hadamard manifold with
$K_M\leq k\leq0$, and $\Gamma$ be a smooth closed
hypersurface immersed in $M$. Suppose that
$\Ric_\Gamma\geq(n-2)k$. Then $\Gamma$ is convex.
\end{theorem}

A subset of a Riemannian manifold is \emph{convex} if each pair
of its points is joined by a unique minimal geodesic which lies in that set. A convex
set with interior points is a \emph{convex body}. A
hypersurface is \emph{convex} if it is embedded
and forms the boundary of a convex body. do Carmo--Warner \cite{docarmo-warner1970} also observed that
closed hypersurfaces $\Gamma$ in an open hemisphere of  $\Sphere^n$ 
are convex if $K_\Gamma\geq 1$. We extend
this result to manifolds with nonnegative curvature. 

\begin{theorem}\label{thm:positive}
Let $M^n$, $n\geq3$, be a complete Riemannian manifold with
$0\leq K_M\leq k$, $k>0$, and $\Gamma$ be a smooth closed
hypersurface immersed in a convex ball of radius less
than $\pi/(2\sqrt k)$ in $M$. Suppose that
$\Ric_\Gamma\geq(n-2)k$. Then $\Gamma$ is convex.
\end{theorem}

The lower bound for $\Ric_\Gamma$ in both theorems is sharp,
as shown in Note~\ref{note:sharp}.
When $K_M\equiv k$, the Gauss equation shows that
$\Ric_\Gamma\geq(n-2)k$ if and only if $K_\Gamma\geq k$, as
both conditions are equivalent to the second fundamental form
$\II_\Gamma$ being \emph{semidefinite}, i.e., positive or
negative semidefinite at each point; see
Note~\ref{note:spaceform}. Thus Theorems~\ref{thm:ricci} and
\ref{thm:positive} indeed extend results of Sacksteder and
do Carmo--Warner. Here the sign of $\II_\Gamma$ may vary from
point to point.
Earlier, Alexander \cite{alexander1977} had extended
these results to Cartan--Hadamard manifolds, provided that
the sign does not vary, i.e., $\II_\Gamma$ is positive
semidefinite everywhere with respect to a continuous unit
normal along $\Gamma$. She asked
\cite{alexander1977}*{Rem.~4} whether this additional
hypothesis is necessary. We show that it is:

\begin{theorem}\label{thm:counterexample}
For every $n\geq3$, there exists a Cartan--Hadamard manifold
$M^n$ which
contains a closed embedded hypersurface with semidefinite
second fundamental form that is not convex. There are also
metrics on $\Sphere^n$, with curvature arbitrarily close to $1$,
which contain such hypersurfaces in arbitrarily small
convex balls.
\end{theorem}

These hypersurfaces are even \emph{locally convex}, i.e., each
of their points has a neighborhood which lies on the boundary
of a convex body; see Section~\ref{sec:metric}. But these
bodies do not all lie on the same side of the hypersurface.
This cannot happen in $\R^n$, $n\geq3$, where by a theorem
of van Heijenoort \cite{vanheijenoort1952} closed locally convex hypersurfaces are convex.
On the other hand, the additional hypothesis in Alexander's theorem
is not needed when $M$ is \emph{Einstein}, i.e., its Ricci curvature
is constant:

\begin{theorem}\label{thm:einstein}
Let $M^n$, $n\geq3$, be an Einstein Cartan--Hadamard manifold, and
$\Gamma$ be a smooth closed hypersurface immersed in $M$ with
semidefinite second fundamental form. Then $\Gamma$ is convex. The
same holds if $M$ is a complete Einstein manifold with
$0\leq K_M\leq k$, $k>0$, and $\Gamma$ lies in a convex ball
of radius less than $\pi/(2\sqrt k)$.
\end{theorem}

Finally, Huang--Wu \cite{huang-wu2013}*{Thm.~1} showed that closed
hypersurfaces $\Gamma$ embedded in $\R^n$ with nonnegative scalar curvature $\Scal_\Gamma$
are \emph{mean convex}, i.e., their mean curvature is nonnegative
with respect to a continuous unit normal. We extend this result as
follows.

\begin{theorem}\label{thm:scalar}
Let $M^n$, $n\geq3$, be a Cartan--Hadamard manifold with 
$K_M\leq k\leq0$, and $\Gamma$ be a smooth closed hypersurface
immersed in $M$ with $\Scal_\Gamma\geq(n-1)(n-2)k$. Then
$\Gamma$ is mean convex. The same holds if $M$ is a complete
Riemannian manifold with $K_M\leq k$, $k>0$, and
$\Gamma$ lies in a convex ball of radius less than
$\pi/(2\sqrt k)$.
\end{theorem}

The main step in the proofs of Theorems~\ref{thm:ricci},
\ref{thm:positive}, \ref{thm:einstein}, and \ref{thm:scalar} is to
show that $\Gamma$ is mean convex.
Otherwise we show, via the Gauss and Codazzi equations, that the
zero set of $\II_\Gamma$ would contain a nonempty
$(1,0)$-set in the sense of White \cite{white2016}, i.e., a
closed set on which no function with positive definite Hessian
could attain a local maximum (Proposition~\ref{prop:sign}). This is
impossible, since the squared distance from a point of
$M$ has positive definite Hessian on $\Gamma$ wherever $\II_\Gamma$
vanishes.

In Theorems~\ref{thm:ricci}, \ref{thm:positive}, and
\ref{thm:einstein}, $\II_\Gamma$ is semidefinite, by the Gauss
equation or by assumption. So, if $\Gamma$ is mean convex,
$\II_\Gamma$ is positive semidefinite
with respect to a continuous unit normal. Then $\Gamma$ is convex by
the theorem of Alexander \cite{alexander1977} when $M$ is a Cartan--Hadamard manifold.
Otherwise, $\Gamma$ is locally convex by a theorem of Bishop
\cite{bishop1974}. Furthermore, $\Gamma$ bounds an immersed disk by
a theorem of Eschenburg \cite{eschenburg1986}, which lies in the
convex ball containing $\Gamma$ by a theorem of Kasue
\cite{kasue1983}, and convexity follows.

To prove Theorem~\ref{thm:counterexample}, we perturb the
standard metric of $\mathbf{H}^n$ or $\Sphere^n$ conformally near a
totally geodesic piece of a convex hypersurface $\Gamma$, which makes
$\II_\Gamma$ negative definite, with respect to the outward normal,
at some points of that piece.

Local characterizations of convex hypersurfaces have a long history going back to Hadamard \cite{hadamard1897}. See \cite{delima2022} for a recent survey of such results, and \cite{ghomi2001,ghomi2002, alexander-ghomi2003,ghomi2017,ghomi-xiong2019} for  characterizations of locally convex hypersurfaces with boundary.

\begin{note}\label{note:complete}
Sacksteder's theorem holds more generally for complete hypersurfaces
in $\R^n$ with nonnegative sectional curvature provided
that some sectional curvature is positive somewhere.
We include another proof of this fact in
Appendix~\ref{app:sacksteder}, via the approach of this paper.
Theorem~\ref{thm:ricci}, however, does not extend to
complete hypersurfaces, even when $K_\Gamma>k$.
For instance, nontrivial coverings of tubes about
geodesics in $\mathbf{H}^3$ are not embedded, although
their intrinsic curvature is zero; see
\cite{spivak:v4}*{p.~84} and
\cite{ghomi2025-convexity}*{Note~4.7}.
\end{note}

\section{A Maximum Principle}
We begin by developing our principal tool for establishing mean convexity:
a maximum principle (Lemma~\ref{lem:tensor}) for symmetric $2$-tensors on Riemannian manifolds, which will be formulated in terms of White's $(1,0)$-sets.

Throughout this section $\Gamma$
may be any connected Riemannian manifold of dimension at least $2$.
A closed subset $E$ of $\Gamma$ is a
\emph{$(1,0)$-set} if, whenever a $\C^2$ function $f$ defined on a
neighborhood of $p\in E$ in $\Gamma$ has a local maximum on $E$ at
$p$, the Hessian $\nabla^2f(p)$
is not positive definite. This is the case $m=1$, $h=0$ of White's
definition of an $(m,h)$-set \cite{white2016}*{Def.~2.1}.
For instance, $E$ is a $(1,0)$-set if each of its points lies in
the interior of a geodesic segment contained in $E$. On the other hand, a
Cartan--Hadamard manifold contains no nonempty compact
$(1,0)$-sets, since the squared distance from any of its points
has positive definite Hessian.

White introduced $(m,h)$-sets, which generalize $m$-dimensional
varieties with mean curvature bounded by $h$, to control the area
blow-up of sequences of such varieties; see
\cite{derosa-kolasinski-santilli2020,gama-delira-mari-demedeiros2022,
maggi-santilli2025}
for other applications. We will use the
following elementary properties:

\begin{lemma}\label{lem:union}
The closure of a union of $(1,0)$-sets is a $(1,0)$-set.
\end{lemma}

\begin{proof}
Let $E\coloneqq\overline{\bigcup_\alpha E_\alpha}$, where each $E_\alpha$ is a
$(1,0)$-set. Suppose that a $\C^2$ function $f$ has a local maximum on $E$
at $p$ and $\nabla^2f(p)$ is positive definite. Subtracting from $f$ a small positive
multiple of a smooth nonnegative function which vanishes only at $p$
makes this maximum strict while preserving positivity
of $\nabla^2f$ near $p$. So there is a ball $B$ centered at $p$ such that
$\nabla^2f$ is positive definite on $\overline B$, and $f<f(p)$ on
$E\cap\partial B$. There are points $p_j\in E_{\alpha_j}$ converging to $p$. For large $j$,
a maximum of $f$ on the compact set $E_{\alpha_j}\cap\overline B$ is
attained in $B$, since $f(p_j)$ is greater than every value of $f$ on
$E\cap\partial B$. This contradicts the $(1,0)$-set property of
$E_{\alpha_j}$.
\end{proof}

\begin{lemma}\label{lem:separation}
Let $U_\pm\subset\Gamma$ be disjoint nonempty open sets whose
closures are $(1,0)$-sets. Then $\Gamma\setminus(U_+\cup U_-)$
contains a nonempty $(1,0)$-set.
\end{lemma}

\begin{proof}
Note that $\overline U_+$ is disjoint from $U_-$. So, by
Lemma~\ref{lem:union}, the closure $C$ of the union of all
$(1,0)$-sets which contain $\overline U_+$ and are disjoint from $U_-$ is the
largest such set. Since $U_\pm$ are nonempty, $C$ is nonempty and proper. Thus $\partial C$ is
nonempty, and
$
\partial C\subset \Gamma\setminus(U_+\cup U_-).
$
We show that $\partial C$ is a $(1,0)$-set.

Suppose, to the contrary, that a $\C^2$ function $f$ has a local
maximum on $\partial C$ at $p$, and $\nabla^2f(p)$ is positive
definite. Let $W$ be a compact neighborhood of $p$, and $W_+$ be
the set of points of $W$ where $f>f(p)$. We may choose $W$ so
that $\nabla^2f$ is positive definite on $W$, and $W_+$ is
connected and disjoint from $\partial C$ (if $df(p)=0$, then
$W_+=W\setminus\{p\}$). Since $C$ is a $(1,0)$-set, $f$
does not have a local maximum on $C$ at $p$. So $W_+$ meets $C$,
which yields that $W_+\subset\Int C$. Then $W_+$ is disjoint from
$\overline U_-$, since $\Int C$ is open and disjoint from $U_-$.
So $p\notin\overline U_-$, since otherwise $f$ would have a local maximum on
$\overline U_-$ at $p$. Thus we may assume that $W$ is disjoint from $\overline U_-$.

Since $p\in\partial C$, there are points $x$ of $W\setminus C$
arbitrarily close to $p$. Let $\gamma$ be a geodesic of $\Gamma$ with
$\gamma(0)=x$, $\gamma'(0)\neq0$, and $(f\circ\gamma)'(0)=0$. Then
$f\circ\gamma$ is strictly convex in $W$, and $f(x)\leq f(p)$, since
$W_+\subset C$. So, if $x$ is sufficiently close to $p$, $\gamma$
contains a segment $\sigma$ in $W$ whose interior contains $x$, and
whose end points lie in $W_+$. Then $C\cup\sigma$ is a $(1,0)$-set,
since the end points of $\sigma$ lie in $C$, and a function with
positive definite Hessian cannot have a local maximum on a geodesic.
But $C\cup\sigma$ contains $\overline U_+$, is disjoint from $U_-$, and
strictly contains $C$. This contradicts the maximality of $C$, and
completes the proof.
\end{proof}

We identify a symmetric $2$-tensor $T$ on $\Gamma$ with the
self-adjoint linear map on each tangent space given by
$\langle Tv,w\rangle=T(v,w)$.
We write $T\geq0$ if $T$ is positive semidefinite, and
$T\geq T'$ if $T-T'\geq0$.
Its trace and divergence are given by
$\tr T\coloneqq\sum_iT(e_i,e_i)$ and
$\diver T\coloneqq\sum_i(\nabla_{e_i}T)e_i$, where $e_i$ is any local orthonormal
frame. Then
\begin{equation}\label{eq:divergence}
\diver(T\nabla u)=\tr(T\nabla^2u)+\langle\diver T,\nabla u\rangle
\end{equation}
for any function $u$. When $T$ is only locally Lipschitz,
$\diver T$ is defined, and \eqref{eq:divergence} holds,
almost everywhere. The inequality in the following lemma ensures
that the last term here is controlled by $T$. It holds trivially
when $T$ is divergence free.

\begin{lemma}[Maximum Principle]\label{lem:tensor}
Let $T$ be a locally Lipschitz symmetric $2$-tensor on $\Gamma$, and
$U\subset\Gamma$ be an open set such that $T\geq0$
with $\tr T>0$ on $U$, and $T$ vanishes on
$\partial U$. Suppose that near each point of $\overline U$ there
is a constant $C\geq0$ such that
$$
\langle\diver T,v\rangle^2
\leq C(\tr T)T(v,v)
$$
almost everywhere on $U$, for every tangent vector $v$.
Then $\overline U$ is a $(1,0)$-set.
\end{lemma}

\begin{proof}
Suppose, towards a contradiction, that a $\C^2$ function $f$ has a local maximum on $\overline U$ at $p$ and $\nabla^2f(p)$ is positive definite. As in the proof of
Lemma~\ref{lem:union}, we may assume that this maximum is strict. Choose a sufficiently
small ball $B$ centered at $p$ such that $\nabla^2f\geq\varepsilon g_\Gamma$ on
$\overline B$, for some $\varepsilon>0$. Set
$u\coloneqq e^{\lambda f}$, for a constant $\lambda>C/(4\varepsilon)$.
Then \eqref{eq:divergence} yields
$$
\frac{\diver(T\nabla u)}{\lambda u}
=\tr(T\nabla^2f)+\langle\diver T,\nabla f\rangle
+\lambda T(\nabla f,\nabla f)
\geq\left(\varepsilon-\frac{C}{4\lambda}\right)\tr T>0
$$
almost everywhere on $U\cap B$. The first inequality holds since
$\tr(T\nabla^2f)\geq\varepsilon\tr T$, and
$|\langle\diver T,\nabla f\rangle|\leq xy\leq\lambda x^2+y^2/(4\lambda)$
for $x=\sqrt{T(\nabla f,\nabla f)}$ and $y=\sqrt{C\tr T}$,
by the assumed inequality.
By strictness of the maximum, we may choose $a<u(p)$ so
that $u<a$ on $\overline U$ near $\partial B$.
Set $\varphi\coloneqq(u-a)_+$.
Let $V$ be the vector field on $B$ which equals $T\nabla u$
on $U\cap B$, and vanishes on the rest of $B$. Then $\varphi V$ is
Lipschitz, since $T$ vanishes on $\partial U$, and is compactly
supported in $B$. Furthermore, by the product rule,
$\diver(\varphi V)=\varphi\diver V+\langle\nabla\varphi,V\rangle$,
which vanishes almost everywhere outside $U\cap\{u>a\}$, where
$\nabla\varphi=\nabla u$. So
$$
0=\int_B\diver(\varphi V)
=\int_{U\cap B\cap\{u>a\}}
\bigl(\varphi\diver(T\nabla u)+T(\nabla u,\nabla u)\bigr)>0,
$$
since $T\geq0$ on $U$, and $\varphi>0$ near $p\in\overline U$.
This contradiction completes the proof.
\end{proof}

When $T$ is divergence free, Lemma~\ref{lem:tensor} follows from
White's theorem that the support of a stationary $1$-dimensional
varifold is a $(1,0)$-set \cite{white2016}*{Cor.~2.8}, since $T$
then determines such a varifold, with weight $\tr T$. In general
this varifold has mean curvature $\diver T/\tr T$, for which that
theorem yields only a weaker conclusion.

Lemma~\ref{lem:tensor} is a maximum principle for the
operator $u\mapsto\diver(T\nabla u)$, which is degenerate
elliptic on $U$, because $T\geq0$ there. When
$T$ is divergence free, this operator
reduces to $u\mapsto\tr(T\nabla^2u)$ by
\eqref{eq:divergence}. In that case
$\tr(T\nabla^2u)>0$ on $U$ whenever $\nabla^2u$ is positive
definite, and the lemma states that such functions cannot attain a
local maximum on $\overline U$. The latter operator, for $T$ equal
to the first Newton transformation of the shape operator,
was introduced by Cheng--Yau \cite{cheng&yau} to study
hypersurfaces of constant scalar curvature in spaces of
constant curvature.

\section{Mean Convexity}\label{sec:sign}

Here we apply our maximum principle (Lemma~\ref{lem:tensor}) to show that a closed hypersurface $\Gamma$ is mean convex
whenever it lies in the domain of a strictly convex function, and a
certain bilinear form $Q$ along $\Gamma$ is positive semidefinite
(Corollary~\ref{cor:convex}). 

Let $\Gamma$ be a hypersurface with a continuous unit normal vector field $\nu$ immersed in a
Riemannian manifold $M^n$, $n\geq3$, with connection $\overline\nabla$. We always assume that our hypersurfaces are connected,  and also that they are \emph{smooth} ($\C^\infty$) for convenience, although $\C^{2,1}$ suffices; see Note~\ref{note:regularity}. The
\emph{shape operator} of $\Gamma$ is given
by $SX\coloneqq\overline\nabla_X\nu$, its \emph{second fundamental form} is defined as
$$
\II_\Gamma(X,Y)\coloneqq\langle SX,Y\rangle=\langle \overline\nabla_X\nu,Y\rangle,
$$
 and
$H\coloneqq\tr S$ is its \emph{mean curvature}. The
\emph{Riemann curvature tensor} of a Riemannian manifold is given by
$R(X,Y)Z\coloneqq\nabla_X\nabla_YZ-\nabla_Y\nabla_XZ-\nabla_{[X,Y]}Z$.
Then the \emph{Ricci curvature} is given by
$\Ric(v,w)\coloneqq\sum_i\langle R(v,e_i)e_i,w\rangle$,
where $e_i$ is any orthonormal basis, and
$\Scal\coloneqq\sum_i\Ric(e_i,e_i)$ is the \emph{scalar curvature}.
For tangent vectors $X$, $Y$, $Z$, $W$ of $\Gamma$, the
\emph{Gauss equation} states that
\begin{equation}\label{eq:gauss}
\langle R_\Gamma(X,Y)Z,W\rangle
=\langle R_M(X,Y)Z,W\rangle
+\langle SY,Z\rangle\langle SX,W\rangle
-\langle SX,Z\rangle\langle SY,W\rangle.
\end{equation}
Let $e_1,\ldots,e_{n-1}$ be an orthonormal
tangent frame of $\Gamma$. Setting $X=W=v$ and $Y=Z=e_i$ in
\eqref{eq:gauss}, and summing over $i$, yields the \emph{contracted Gauss
equation}
\begin{equation}\label{eq:contracted}
\Ric_\Gamma(v,v)
=\sum_{i=1}^{n-1}\langle R_M(v,e_i)e_i,v\rangle
+H\langle Sv,v\rangle-|Sv|^2.
\end{equation}
Furthermore, the \emph{Codazzi equation} states that
\begin{equation}\label{eq:codazzieq}
(\nabla_XS)Y-(\nabla_YS)X=R_M(X,Y)\nu.
\end{equation}
Setting $X=e_i$ and $Y=v$,
taking the inner product with $e_i$, and summing over $i$, yields
the \emph{contracted Codazzi equation}
\begin{equation}\label{eq:codazzi}
\langle\diver S-\nabla H,v\rangle=\Ric_M(\nu,v).
\end{equation}
Setting $v=e_j$ in \eqref{eq:contracted}, and summing over $j$,
yields
\begin{equation}\label{eq:scalar}
\Scal_\Gamma={\Scal_M}-2\Ric_M(\nu,\nu)+H^2-|S|^2,
\end{equation}
where $|S|^2\coloneqq\tr(S^2)$. Let $T\coloneqq H{\Id}-S$ be the
first Newton transformation of $S$
\cite{reilly1973b,rosenberg:constant}, and, on the tangent spaces
of $M$ at points of $\Gamma$, set
$$
Q\coloneqq{\Ric_M}+\frac12({\Scal_\Gamma}-\Scal_M)g_M,
$$
where $g_M$ is the metric of $M$.
Thus $Q$ is the
\emph{Einstein tensor} ${\Ric_M}-\frac12\Scal_M\,g_M$ of $M$
shifted by $\frac12\Scal_\Gamma\,g_M$.
By  \eqref{eq:codazzi} and \eqref{eq:scalar}, we have
\begin{equation}\label{eq:Q}
2Q(\nu,\nu)=H^2-|S|^2,
\qquad
Q(\nu,v)=-\langle\diver T,v\rangle
\end{equation}
for tangent vectors $v$ of $\Gamma$.  

\begin{proposition}\label{prop:sign}
Suppose that $Q\geq0$. Then $\II_\Gamma$ vanishes wherever $H$
does. Furthermore, if $H$ takes both signs, then the zero set of
$\II_\Gamma$ contains a nonempty $(1,0)$-set.
\end{proposition}

\begin{proof}
By \eqref{eq:Q}, $H^2-|S|^2=2Q(\nu,\nu)\geq0$. So $|S|\leq|H|$,
which yields that $Z\coloneqq\{H=0\}=\{S=0\}$. Set
$U_+\coloneqq\{H>0\}$. Then $T$
vanishes on $\partial U_+$, while $T\geq0$ and
$\tr T=(n-2)H>0$ on $U_+$.
Locally, there is a constant $L\geq0$ such that $Q\leq Lg_M$. So,
by \eqref{eq:Q} and Cauchy--Schwarz, for unit tangent vectors $v$
of $\Gamma$ on $U_+$ we have
$$
\langle\diver T,v\rangle^2
\leq Q(\nu,\nu)Q(v,v)
\leq\frac{L}{2}(H^2-|S|^2)
\leq LH\,T(v,v)
=\frac{L}{n-2}(\tr T)T(v,v).
$$
The last inequality holds since $|S|^2\geq\langle Sv,v\rangle^2$
and $T(v,v)=H-\langle Sv,v\rangle$, while
$H^2-x^2\leq2H(H-x)$ for all real numbers $x$.
Thus $\overline{U}_+$ is a $(1,0)$-set by
Lemma~\ref{lem:tensor}. Applying the same
argument with $-\nu$ in place of $\nu$ shows that the closure
$\overline{U}_-$ of $U_-\coloneqq\{H<0\}$ is also a $(1,0)$-set.
If $H$ takes both signs, then $U_\pm$ are nonempty. So
$Z=\Gamma\setminus(U_+\cup U_-)$ contains a nonempty $(1,0)$-set by Lemma~\ref{lem:separation}, as desired.
\end{proof}

We now show that $H$ cannot change sign if $\Gamma$ is closed,
$Q\geq0$, and $M$ admits a \emph{strictly convex function} near
$\Gamma$, i.e., a $\C^2$ function with positive definite Hessian.

\begin{corollary}\label{cor:convex}
Suppose that $\Gamma$ is closed and $Q\geq0$. If $\Gamma$ lies in
an open subset of $M$ which admits a strictly convex function,
then $H\geq0$ with respect to $\nu$ or $-\nu$.
\end{corollary}
\begin{proof}
Suppose that $H$ takes both signs. Then,
by Proposition~\ref{prop:sign}, the zero set $Z$ of $\II_\Gamma$ contains a
nonempty $(1,0)$-set $E$. Let $h$ be a strictly convex function
on an open subset of $M$ which contains
$\Gamma$. Since $\II_\Gamma$ vanishes on
$Z$, we have
$\nabla^2(h|_\Gamma)=\overline\nabla^2h|_{T\Gamma}$ there, which
is positive definite. But $h|_\Gamma$ attains a maximum on $E$,
since $E$ is nonempty and compact, which contradicts the
$(1,0)$-set property of $E$.
\end{proof}

\section{Proof of Theorem~\ref{thm:ricci}}\label{sec:ricci}

First we check, for $\Gamma$ and $M$ as in
Section~\ref{sec:sign}, that the curvature bounds in
Theorems~\ref{thm:ricci}, \ref{thm:positive}, and
\ref{thm:scalar} imply that $Q\geq0$.

\begin{lemma}\label{lem:Q}
Suppose that $K_M\leq k$. If $\Scal_\Gamma\geq(n-1)(n-2)k$, then
$Q\geq0$. If $\Ric_\Gamma\geq(n-2)k$, then $Q\geq0$ and
$\II_\Gamma$ is semidefinite.
\end{lemma}

\begin{proof}
For any unit tangent vector $w$ of $M$ at a point of $\Gamma$,
${\Scal_M}-2\Ric_M(w,w)$ is a sum of $(n-1)(n-2)$ sectional
curvatures of $M$. So, if $\Scal_\Gamma\geq(n-1)(n-2)k$, then
$$
2Q(w,w)={\Scal_\Gamma}-\bigl({\Scal_M}-2\Ric_M(w,w)\bigr)\geq0.
$$
Next suppose that $\Ric_\Gamma\geq(n-2)k$. Then
$\Scal_\Gamma\geq(n-1)(n-2)k$, and so $Q\geq0$, as desired. Furthermore,
\eqref{eq:contracted} yields
$$
H\langle Sv,v\rangle-|Sv|^2
=\Ric_\Gamma(v,v)-\sum_{i=1}^{n-1}\langle R_M(v,e_i)e_i,v\rangle
\geq0
$$
for unit tangent vectors $v$ of $\Gamma$, since the last sum
consists of $n-2$ sectional curvatures of $M$. Thus every principal
curvature $\kappa_i$ satisfies $\kappa_i(H-\kappa_i)\geq0$.
Consequently $S\geq0$ where $H>0$, $S\leq0$ where $H<0$, and
$S=0$ where $H=0$. So $S$, and therefore $\II_\Gamma$, is
semidefinite.
\end{proof}

\begin{proof}[Proof of Theorem~\ref{thm:ricci}]
After replacing $\Gamma$ by its orientable double cover, we may
assume that $\Gamma$ is orientable, and thus has a continuous unit normal $\nu$.
Then $\II_\Gamma$ is semidefinite and $Q\geq0$ by
Lemma~\ref{lem:Q}.
Fix $q\in M$, and let $h(x)\coloneqq\dist_M(q,x)^2/2$. Then
$\overline\nabla^2h\geq g_M$ by standard Hessian comparison
\cite{lee2018}*{Thm.~11.7}, since $K_M\leq0$. So
$H\geq0$ with respect to $\nu$ or $-\nu$, by
Corollary~\ref{cor:convex}, which yields $\II_\Gamma\geq0$. Alexander's theorem
\cite{alexander1977}*{Thm.~1} now implies that $\Gamma$ is convex.
\end{proof}

\begin{note}\label{note:spaceform}
When $K_M\equiv k$, the conditions $\Ric_\Gamma\geq(n-2)k$,
$K_\Gamma\geq k$, and semidefiniteness of $\II_\Gamma$ are
equivalent. Indeed, if $\Ric_\Gamma\geq(n-2)k$, then $\II_\Gamma$ is
semidefinite by Lemma~\ref{lem:Q}. Next, if $\II_\Gamma$
is semidefinite, then $K_\Gamma\geq k$, since by the Gauss equation
\eqref{eq:gauss} the sectional curvature of $\Gamma$ with respect to
a tangent plane is $k$ plus the determinant of the restriction of
$\II_\Gamma$ to that plane. Finally, if $K_\Gamma\geq k$, then
$\Ric_\Gamma\geq(n-2)k$, since $\Ric_\Gamma(v,v)$ is a sum of $n-2$
sectional curvatures of $\Gamma$ when $|v|=1$.
\end{note}

\begin{note}\label{note:pointwise}
For $p\in\Gamma$, let $k_p$ be the maximum sectional curvature of $M$
at $p$. The proof of Lemma~\ref{lem:Q} still holds when $k$ is
replaced by $k_p$. So
Theorem~\ref{thm:ricci} holds when
the condition $\Ric_\Gamma\geq(n-2)k$ is replaced by
$\Ric_\Gamma\geq(n-2)k_p$ at every point $p$ of $\Gamma$. The same holds for Theorem~\ref{thm:positive}, which is proved in the next section.
See Note~\ref{note:scalar} for a sharper condition, and
Note~\ref{note:sharp} for examples which show that $k$ cannot be
replaced by a smaller constant.
\end{note}

\section{Proof of Theorem~\ref{thm:positive}}\label{sec:positive}

First we show, as in the proof of
Theorem~\ref{thm:ricci}, that $\II_\Gamma\geq0$ with respect
to a continuous unit normal (Section~\ref{sec:semidefinite}). Then we push
$\Gamma$ slightly inward
to obtain a hypersurface with positive definite
second fundamental form, which bounds an immersed disk
by a theorem of Eschenburg. Gluing this disk to the collar
between the two hypersurfaces yields an immersed disk
bounded by $\Gamma$ (Section~\ref{sec:disk}). Finally we show
that the latter disk is embedded
and convex, via theorems of Kasue and Bishop (Section~\ref{sec:embedding}).

\subsection{Semidefiniteness}\label{sec:semidefinite}
After replacing $\Gamma$ by its orientable double cover, we may
assume that $\Gamma$ is orientable.
Let $B$ be the ball in the statement of Theorem~\ref{thm:positive},
$q$ be its center, and set
$
h\coloneqq\rho^2/2,
$
for
$
 \rho(x)\coloneqq\dist_M(q,x).
$
Let $r_0$ be the maximum
of $\rho$ on $\Gamma$. No point of $B$ is a cut point
of another, since $B$ is convex, $K_M\leq k$, and
the diameter of $B$ is less than $\pi/\sqrt k$. So, since the cut
locus of $q$ is closed, there exists $r$, with
$r_0<r<\pi/(2\sqrt k)$, such that the open ball $B'$ of radius $r$
centered at $q$ contains no cut points of $q$ either. Then $h$
is smooth on $B'$. We
claim that
\begin{equation}\label{eq:h}
\overline\nabla^2h\geq\sqrt kr\cot(\sqrt kr)g_M
\end{equation}
on $B'$. To see this note that, since $K_M\leq k$,
$\overline\nabla^2\rho\geq\sqrt k\cot(\sqrt k\rho)(g_M-d\rho\otimes d\rho)$
on $B'\setminus\{q\}$ by the Hessian comparison theorem
\cite{lee2018}*{Thm.~11.7}. Consequently
$$
\overline\nabla^2h=d\rho\otimes d\rho+\rho\overline\nabla^2\rho
\geq\sqrt k\rho\cot(\sqrt k\rho)g_M,
$$
since $s\cot s\leq1$ for $0<s<\pi/2$. This yields \eqref{eq:h}, since
$s\cot s$ is decreasing on that interval. Let $f\colon\Gamma\to B$ denote the immersion of $\Gamma$.
Then $f$ has a unit normal $\nu$, since $\Gamma$ and
$B'$ are both orientable. Let $S$ and $H$ be the
corresponding shape operator and mean curvature. Then $S$ is
semidefinite and $Q\geq0$ by Lemma~\ref{lem:Q}. So, by \eqref{eq:h} and
Corollary~\ref{cor:convex}, after replacing $\nu$ by $-\nu$ if necessary, we have
$H\geq0$, and therefore $S\geq0$ everywhere.

\subsection{The immersed disk}\label{sec:disk}
First we approximate $f$ by an immersion with
positive definite second fundamental form. Define
$F\colon\Gamma\times[0,t_0]\to M$ by
$F(p,t)\coloneqq\exp_{f(p)}(-t\nu(p))$. We may choose
$t_0>0$ so small that $F$ is an immersion into $B'$. Endow
$\Gamma\times[0,t_0]$ with the metric induced by $F$. Then
the integral curves of $\partial_t$ are unit speed geodesics
orthogonal to the slices
$\Gamma\times\{t\}$, whose shape operators are given by
$S_tX\coloneqq-\nabla_X\partial_t$, with $S_0=S$. By the Riccati
equation,
$\nabla_{\partial_t}S_t=S_t^2+R(\cdot,\partial_t)\partial_t\geq0$,
since $K_M\geq0$. So $S_t\geq0$, or
$\nabla^2(-t)\geq0$. Now set
$$
\psi\coloneqq\varepsilon\,h\circ F-t,\qquad
0<\varepsilon<\min\{1/r,t_0/r^2\}.
$$
Then $\nabla^2\psi$ is positive definite, due to
\eqref{eq:h}. Furthermore, since $|\overline\nabla h|\leq r$ and
$0\leq h\leq r^2/2$ on $B'$, we have $\partial\psi/\partial t<0$, $\psi\geq0$
on $\Gamma\times\{0\}$, and $\psi<-t_0/2$ on $\Gamma\times\{t_0\}$.
So the level set $\psi=-t_0/2$ is the graph of a smooth function
$t_\varepsilon\colon\Gamma\to(0,t_0)$, and
$f_\varepsilon(p)\coloneqq F(p,t_\varepsilon(p))$ is an immersion. With
respect to the unit normal $\nabla\psi/|\nabla\psi|$, the shape operator of
$f_\varepsilon$ is the restriction of $\nabla^2\psi/|\nabla\psi|$, and is
therefore positive definite.

Since $M$ is complete with $K_M\geq0$, a theorem of Eschenburg
\cite{eschenburg1986}*{Thm.~A} now yields that $f_\varepsilon$ extends to
an immersion of an $n$-dimensional disk into $M$, which
lies locally along its boundary on the side of $f_\varepsilon$
opposite to $\nabla\psi$. Gluing this disk to the
region $t\leq t_\varepsilon$ of $\Gamma\times[0,t_0]$, we obtain a
compact connected Riemannian manifold $\Omega$ with boundary
$\partial\Omega=\Gamma$, and an isometric immersion
$\overline f\colon\Omega\to M$ with $\overline f=f$ on $\partial\Omega$, such that
$\nu$ is the outward normal along $\partial\Omega$.

\subsection{Convexity}\label{sec:embedding}
It remains to show that $\overline f$ is one-to-one and $\overline f(\Omega)$ is
convex. First we claim that $\overline f(\Omega)\subset B$. To see this
choose $r'$ with
$r_0<r'<r$, and suppose, towards a contradiction, that
$\Sigma\coloneqq\{\rho\circ\overline f=r'\}$ is not empty. Since $\overline f$ is a
local isometry, $\Sigma$ is a compact hypersurface in the interior of
$\Omega$. 

Let $D$ be the component of $\{\rho\circ\overline f\leq r'\}$
which contains $\partial\Omega$. Since $\Omega$ is connected, $D$ is a
compact manifold whose boundary consists of $\partial\Omega$ and at least
one component of $\Sigma$. With respect to the outward normal of
$D$, the mean curvature of $\partial D$ is nonnegative on $\partial\Omega$,
since $S\geq0$, and positive on $\Sigma$, by the estimate for
$\overline\nabla^2\rho$ in Section~\ref{sec:semidefinite}. Since
$D$ has nonnegative Ricci curvature, it is then isometric to the
product of a closed manifold with an interval, by a theorem of Kasue
\cite{kasue1983}*{Thm.~B}. So $\partial D$ is totally geodesic,
which is a contradiction. So $\Sigma=\emptyset$. Since $r'$ is
arbitrary, and $\Omega$ is connected, it follows that
$\rho\circ\overline f\leq r_0$ on $\Omega$, which establishes the claim.

Since $S\geq0$, $\Gamma$ is locally convex by a theorem of
Bishop \cite{bishop1974}, where the convex bodies lie on the
side of $\Gamma$ opposite to $\nu$.
So shortest curves in $\Omega$ are
geodesics, which $\overline f$ maps to geodesics in $B$.
The geodesics in $\overline f(\Omega)$ are minimal, since otherwise
they would contain a cut point of their initial point, whereas we
showed in Section~\ref{sec:semidefinite} that no point of $B$ is a
cut point of another.
For any $x$, $y\in\Omega$, the image under $\overline f$ of a shortest
curve from $x$ to $y$ is a minimal geodesic of $M$. So
$\dist_M(\overline f(x),\overline f(y))=\dist_\Omega(x,y)$.
Thus $\overline f$ is an embedding. In particular $f$ is an
embedding and $\Gamma$ bounds $\overline f(\Omega)$. Furthermore,
$\overline f(\Omega)$ contains the minimal geodesic joining any pair of
its points, and is therefore convex, which completes the proof. \qed

\begin{note}\label{note:kasue}
The claim that $\overline f(\Omega)\subset B$ in
Section~\ref{sec:embedding} may also be established without
Kasue's theorem, via the second variation formula. Indeed, a
shortest curve in $\Omega$ between $\partial\Omega$ and $\Sigma$ is
a geodesic orthogonal to both, which may be shortened by a variation
along a parallel normal vector field, since $K_M\geq0$, $S\geq0$,
and $\nabla^2(\rho\circ\overline f)$ is positive definite on the
tangent spaces of $\Sigma$.
\end{note}

\section{Proof of Theorem~\ref{thm:counterexample}}

The second fundamental form of a convex hypersurface is positive
semidefinite with respect to its \emph{outward normal}, i.e., the
unit normal which points away from the convex body that it bounds.
First we construct a convex hypersurface $\Gamma$ in $\mathbf{H}^n$
or $\Sphere^n$ which has a totally geodesic piece
(Section~\ref{sec:hypersurface}). Then we perturb the standard
metric conformally near this piece, so that $\II_\Gamma$ becomes
negative definite, with respect to the outward normal, at some
points of the piece, while it remains semidefinite everywhere
(Section~\ref{sec:metric}). Finally we show that, in the case of
$\Sphere^n$, $\Gamma$ lies in a small convex ball of the perturbed
metric (Section~\ref{sec:balls}).

\subsection{The hypersurface}\label{sec:hypersurface}
Let $M_0$ be $\mathbf{H}^n$ or $\Sphere^n$, $g_0$ be its
standard metric, and $\Gamma\subset M_0$ be a closed
convex hypersurface which contains a nonempty open set
$U$ lying in a totally geodesic hypersurface $\Pi$ of $M_0$.
When $M_0=\Sphere^n$, we assume in addition that $\Gamma$
lies in a ball of radius $r/2$ centered at a point $q$,
for some $r<\pi/8$.

To construct $\Gamma$, let $\chi\geq0$ be a
smooth convex function on $[0,\infty)$ which vanishes
precisely on $[0,1]$. Then $\chi(|y|^2)+t^2\leq1$, for
$(y,t)\in\R^{n-1}\times\R$, defines a convex body $K$ in $\R^n$
with smooth boundary $\partial K$, which is flat where $|y|<1$.
Now regard $\Sphere^n$ as the unit sphere in $\R^{n+1}$, and
$\mathbf{H}^n$ as the upper sheet of the hyperboloid
$x_1^2+\dots+x_n^2-x_{n+1}^2=-1$ in Minkowski space. The
\emph{Beltrami map} $x\mapsto x/x_{n+1}$ projects the open upper
hemisphere of $\Sphere^n$, or $\mathbf{H}^n$, from the origin
into the hyperplane $x_{n+1}=1$, which we identify with $\R^n$
\cite{docarmo-warner1970,delima-deandrade2019}.
It is a projective transformation onto $\R^n$, or onto the open
unit ball of $\R^n$ respectively, and thus preserves geodesics
and convex sets. So its inverse maps a
small homothetic copy of $\partial K$ to the desired
hypersurface $\Gamma$.

\subsection{The metric}\label{sec:metric}
Next we perturb $g_0$ conformally near $U$.
Let $\nu_0$ be the outward unit normal of $\Gamma$ in
$g_0$, and $s$ be the signed distance from $\Pi$ in $g_0$,
whose gradient coincides with $\nu_0$ on $U$. Furthermore,
let $\eta\geq0$ be a smooth function on $M_0$ with compact
support, which is positive at some point of $U$, such
that $s$ is smooth on the support of $\eta$, and this
support meets $\Gamma$ only in $U$. For $\varepsilon>0$,
set
$$
g\coloneqq e^{2u}g_0,
\qquad
u\coloneqq-\varepsilon s\eta.
$$
Then $g$ coincides with $g_0$ outside a compact set, and
converges smoothly to $g_0$ as $\varepsilon\to0$. So, for
small $\varepsilon$, the sectional curvatures of $g$ are
arbitrarily close to those of $g_0$. In particular, when
$M_0=\mathbf{H}^n$, $(M_0,g)$ is a Cartan--Hadamard
manifold.
Let $\nabla^0$ and $\nabla$ denote the connections of
$g_0$ and $g$ respectively. Then \cite{lee2018}*{Prop.~7.29}
$$
\nabla_XY=\nabla^0_XY+du(X)Y+du(Y)X-g_0(X,Y)\nabla^0u,
$$
where $\nabla^0u$ is the gradient of $u$ in $g_0$. So the
shape operators $S_0X\coloneqq\nabla^0_X\nu_0$ and
$SX\coloneqq\nabla_X\nu$ of $\Gamma$, where
$\nu\coloneqq e^{-u}\nu_0$, are related by
$$
S=e^{-u}\big(S_0+du(\nu_0)\Id\big).
$$
We have $u=0$ on $\Gamma$, since $s=0$ on $U$. Furthermore,
$du(\nu_0)=-\varepsilon\eta$ on $U$, while $u$ vanishes
near every point of $\Gamma\setminus U$. Finally, $S_0=0$
on $U$. Thus
$$
S=-\varepsilon\eta\Id\;\;\text{on}\;\;U,
\qquad\text{and}\qquad
S=S_0\;\;\text{on}\;\;\Gamma\setminus U.
$$

Since $\Gamma$ is convex in $g_0$, $S_0\geq0$. So
$\II_\Gamma$ is semidefinite in $g$.
But $S$ is negative definite at points of $U$ where
$\eta>0$, and positive definite at a farthest point of
$\Gamma$ from a point of $U$ in $g_0$, by comparison with
a geodesic sphere. Thus $\Gamma$ is not
convex in $g$, which establishes the first part of the theorem.
Still, $\Gamma$ is locally convex in $g$, by Bishop's theorem
\cite{bishop1974}, since $S\leq0$ on $U$, and $S\geq0$ on the
complement of the support of $\eta$ in $\Gamma$.

\subsection{Convex balls}\label{sec:balls}
It remains to show that when $M_0=\Sphere^n$, and
$\varepsilon$ is small, $\Gamma$ lies in a convex ball of
radius $r$ in $g$. Let $B$, $B'$ be the balls of radius
$r$, $2r$ centered at $q$ in $g$. For small $\varepsilon$,
$\Gamma\subset B$, and the curvature of $g$ lies strictly
between $1/2$ and $2$. So the injectivity radius of $g$ is
at least $\pi/\sqrt2>4r$, by Klingenberg's estimate for
quarter pinched manifolds
\cite{eschenburg1986}*{Thm.~C}. Then every pair of
points of $B$ may be joined by a unique minimal geodesic
of $g$, which lies in $B'$ by the triangle inequality.
Furthermore, $B'$ contains no cut points of $q$, and
$2r<\pi/(2\sqrt2)$. So the proof of \eqref{eq:h} shows
that $\rho^2$ is strictly convex on $B'$,
where $\rho$ is the distance from $q$ in $g$. Hence the
geodesic lies in $B$. So $B$ is convex, which completes
the proof of Theorem~\ref{thm:counterexample}. \qed

\begin{note}\label{note:sharp}
Since $u=0$ on $\Gamma$, the metrics induced on $\Gamma$ by
$g$ and $g_0$ coincide. So, by the Gauss equation in
$g_0$, the sectional curvatures of $\Gamma$ are at least
$-1$ when $M_0=\mathbf{H}^n$, and at least $1$ when
$M_0=\Sphere^n$, while the curvature of $g$ is
arbitrarily close to these values. Thus, after rescaling $g$, in
Theorems~\ref{thm:ricci} and~\ref{thm:positive} the
condition $\Ric_\Gamma\geq(n-2)k$ cannot be relaxed to
$\Ric_\Gamma\geq(n-2)(k-\delta)$ for any $\delta>0$.
The same examples show that the scalar curvature bound in
Theorem~\ref{thm:scalar} is sharp, since
$\Scal_\Gamma\geq(n-1)(n-2)(k-\delta)$ while $H$ takes both signs.
\end{note}

\section{Proofs of Theorems~\ref{thm:einstein} and \ref{thm:scalar}}\label{sec:einstein}

As we saw in the proofs of
Theorems~\ref{thm:ricci} and \ref{thm:positive}, $\Gamma$ lies in
an orientable open subset of $M$ which admits a
strictly convex function $h$. So in each case we check that
$Q\geq0$, and then apply Corollary~\ref{cor:convex}.

\begin{proof}[Proof of Theorem~\ref{thm:einstein}]
We may again assume that $\Gamma$ has a continuous
unit normal $\nu$. Let $S$ and $H$ be the corresponding shape
operator and mean curvature. Since $M$ is Einstein,
$\Ric_M=\lambda g_M$ for some constant $\lambda$. So
\eqref{eq:scalar} yields
$
Q=\frac12(H^2-|S|^2)g_M\geq0,
$
where the inequality holds since $S$ is semidefinite. Thus
$H\geq0$ with respect to $\nu$ or $-\nu$, by
Corollary~\ref{cor:convex}, which yields $S\geq0$. The rest of the
proofs of Theorems~\ref{thm:ricci} and \ref{thm:positive} do not
use the lower bound for $\Ric_\Gamma$. So they apply verbatim to complete the
proof of the first and second parts of Theorem~\ref{thm:einstein}
respectively.
\end{proof}

\begin{proof}[Proof of Theorem~\ref{thm:scalar}]
First suppose that $\Gamma$ is orientable, with unit normal $\nu$.
Then $Q\geq0$ by Lemma~\ref{lem:Q}. So $H\geq0$ with respect to
$\nu$ or $-\nu$, by Corollary~\ref{cor:convex}.
If $\Gamma$ is not orientable, then the
above applies to its orientable double cover, where $H$ changes
sign under the deck transformation. So $H$, and therefore $S$,
vanishes identically, by Proposition~\ref{prop:sign}. Then $h|_\Gamma$ has positive definite
Hessian everywhere, which is not possible, since $\Gamma$ is
closed. So $\Gamma$ is orientable, and mean convex.
\end{proof}

\begin{note}\label{note:scalar}
Let $\lambda$ be the smallest eigenvalue of $\Ric_M$ at each point
of $\Gamma$. Then $Q\geq0$ if and only if
$\Scal_\Gamma\geq{\Scal_M}-2\lambda$. So the lower bound for scalar curvature in
Theorem~\ref{thm:scalar} may be relaxed to ${\Scal_M}-2\lambda$. In
particular, when $M$ is Einstein, with $\Ric_M=\lambda g_M$, this
bound is $(n-2)\lambda$.

Similarly, the lower bound for $\Ric_\Gamma$ in
Theorems~\ref{thm:ricci} and \ref{thm:positive} may be relaxed to
the maximum $\beta$ of $\Ric_M(v,v)-K_M(v,w)$ over orthonormal
vectors $v$, $w$ at each point of $\Gamma$, where $K_M(v,w)$ is the
sectional curvature of the plane spanned by $v$ and $w$. Indeed, if
$\Ric_\Gamma\geq\beta$, then $\Scal_\Gamma\geq(n-1)\beta\geq{\Scal_M}-2\lambda$, since
${\Scal_M}-2\Ric_M(w,w)=\sum_i\bigl(\Ric_M(e_i,e_i)-K_M(e_i,w)\bigr)$
for any orthonormal basis $w,e_1,\dots,e_{n-1}$. Furthermore, by
\eqref{eq:contracted}, every principal curvature $\kappa_i$ of
$\Gamma$, with principal direction $e_i$, satisfies
$
\kappa_i(H-\kappa_i)
=\Ric_\Gamma(e_i,e_i)-\Ric_M(e_i,e_i)+K_M(e_i,\nu)\geq0.
$
So the conclusions of Lemma~\ref{lem:Q} hold. This
sharpens Note~\ref{note:pointwise}, since $\beta\leq(n-2)k_p$.

In dimension three, $Q\geq0$ is equivalent to
$K_\Gamma(p)\geq k_p$, where $k_p$ is the maximum ambient
sectional curvature at $p$. A uniform strict version of this
inequality, $\min_\Gamma K_\Gamma>\sup_M K_M$, appears in
Pogorelov's work on isometric embeddings of $\Sphere^2$
\cite{pogorelov1973} and in the discussion of ellipticity
by Guan--Lu \cite{guan-lu2017}*{Sec.~4}.

Finally, the Einstein condition in Theorem~\ref{thm:einstein} is used
only to compute $Q$. So it suffices that $\Ric_M$ be a multiple of
$g_M$ at each point of $\Gamma$. Furthermore, in
Theorem~\ref{thm:positive}, and the second parts of
Theorems~\ref{thm:einstein} and \ref{thm:scalar}, the bound
$K_M\leq k$ is used only on a neighborhood of the ball containing
$\Gamma$.
\end{note}

\begin{note}\label{note:regularity}
Theorems~\ref{thm:ricci}, \ref{thm:positive}, \ref{thm:einstein},
and \ref{thm:scalar} hold for $\C^{2,1}$ hypersurfaces. Indeed, $S$ is then
locally Lipschitz, the curvature of $\Gamma$ is defined almost
everywhere, and the Gauss and Codazzi equations \eqref{eq:gauss},
\eqref{eq:codazzieq} hold almost everywhere. Since
Lemma~\ref{lem:tensor} holds for locally
Lipschitz tensors, the sign argument in Proposition~\ref{prop:sign}
applies.
Since $\nu$ is $\C^{1,1}$, so are the normal exponential map $F$ and
its velocity $\partial_tF$. Wherever $F$ is nonsingular, the normal
parameter has gradient $(\partial_tF)\circ F^{-1}$ in ambient
coordinates. Thus the parameter and its level hypersurfaces are
$\C^{2,1}$, so Bishop's theorem
\cite{bartolo-caponio-germinario-sanchez2011}*{Thm.~1.1} applies
to $\Gamma$ and to the parallel hypersurfaces in Alexander's proof
\cite{alexander1977}*{Thm.~1}.
In the smooth structure induced by $F$ on the interior of the collar
in Section~\ref{sec:disk}, $\psi=\varepsilon h\circ F-t$ is therefore
$\C^{2,1}$. On a compact band about $\psi=-t_0/2$, a sufficiently close
smooth approximation in $\C^2$ preserves the positive definite
Hessian and the negative $t$-derivative. Its corresponding level is
still a graph over $\Gamma$, which $F$ immerses as a
smooth hypersurface with positive definite second
fundamental form. Eschenburg's theorem
\cite{eschenburg1986}*{Thm.~A} now applies.
Finally, in Section~\ref{sec:embedding}, Kasue's theorem may be
applied after $\partial\Omega$ is replaced by a hypersurface of
this type in the collar, which may be chosen arbitrarily close to
$\partial\Omega$.
\end{note}

\appendix
\section{Sacksteder's Theorem}\label{app:sacksteder}

Theorem~\ref{thm:ricci} yields Sacksteder's theorem
\cite{sacksteder1960} only for closed hypersurfaces. Here we
include a proof of the full theorem, which applies to complete hypersurfaces in $\R^n$. It combines Proposition~\ref{prop:sign} with
the weak fundamental
theorem of hypersurfaces of Chen--Li \cite{chen-li2018}*{Thm.~5.2}
and the global convexity theorem of Jonker--Norman
\cite{jonker-norman1973}*{pp.~537--538}, which extends the theorem
of van Heijenoort \cite{vanheijenoort1952}.
A short argument was given by do Carmo--Lima
\cite{docarmo-lima1971}, when all sectional curvatures
are positive at some point; however, Currier
\cite{currier1989}*{p.~420} found a gap in that argument,
which he closed only for $n\geq4$.

\begin{theorem}[Sacksteder]\label{thm:sacksteder}
Let $\Gamma$ be a complete hypersurface immersed in
$\R^n$, $n\geq3$, whose sectional curvatures are nonnegative and not
identically zero. Then $\Gamma$ is convex.
\end{theorem}

The argument below requires only that the shape operator of
$\Gamma$ be locally Lipschitz, since it uses the Codazzi
equation only almost everywhere. So
Theorem~\ref{thm:sacksteder} holds for $\C^{2,1}$
hypersurfaces. Sacksteder assumed $\C^n$ regularity, due to
his use of Sard's theorem \cite{sacksteder1960}*{p.~615}.

\begin{proof}[Proof of Theorem~\ref{thm:sacksteder}]
After replacing $\Gamma$ by its universal cover, we may assume that
$\Gamma$ is simply connected. Let $f\colon\Gamma\to\R^n$ be the
given immersion, and $g$ be its induced metric, which is complete
and nonflat. Choose a continuous unit normal, and let
$S$ and $H\coloneqq\tr S$ be its shape operator and mean curvature. The
Gauss equation makes $S$ semidefinite. In particular,
$Z\coloneqq\{H=0\}=\{S=0\}$.
It suffices to show that $H$ does not take both signs. Indeed, then
$S\geq0$ after choosing the normal appropriately. So  $f$  is
locally convex. By Jonker--Norman
\cite{jonker-norman1973}*{pp.~537--538}, a complete locally convex
immersion with nonflat induced metric is  convex. 

Set $\widetilde S\coloneqq\sign(H)S$. Then $\widetilde S\geq0$, and
$\widetilde S=\pm S$ at each point. So $\widetilde S$ satisfies the
Gauss equation \eqref{eq:gauss} with respect to $g$, since the
right hand side of \eqref{eq:gauss} does not change when $S$ is
replaced by $-S$. Furthermore, $\widetilde S$ is locally Lipschitz,
since $S$ is locally Lipschitz and vanishes on $Z$. So $\widetilde S$ is
differentiable almost everywhere, and
$\nabla\widetilde S=\sign(H)\nabla S$, since the derivatives of
$S$ and $\widetilde S$ vanish almost everywhere on $Z$. Thus,
since $S$ satisfies the Codazzi equation \eqref{eq:codazzieq}, so
does $\widetilde S$ almost everywhere, and thus in the sense
of distributions.

The weak fundamental theorem of hypersurfaces
\cite{chen-li2018}*{Thm.~5.2} therefore gives an immersion
$\widetilde f\colon\Gamma\to\R^n$ with induced metric $g$
and shape operator $\widetilde S$. Taking
$p>n-1$, $\widetilde f$ is locally $W^{2,p}$. So, by Sobolev
embedding, $d\widetilde f$ and the unit normal $\widetilde\nu$ of
$\widetilde f$ are continuous. Furthermore, by the Gauss formula,
\begin{equation}\label{eq:gaussformula}
\overline\nabla_X\bigl(d\widetilde f(Y)\bigr)
=d\widetilde f(\nabla_XY)-\langle\widetilde SX,Y\rangle\widetilde\nu
\end{equation}
for smooth vector fields $X$, $Y$ on $\Gamma$. So the second
derivatives of $\widetilde f$ are continuous as well. Thus
$\widetilde f$ is $\C^2$.
The immersion $\widetilde f$ is complete, since its induced metric is
$g$. So, since $\widetilde S\geq0$, the above argument shows that
$\widetilde f$ is an embedding onto the boundary of a convex body
$K$. Thus we may identify $\Gamma$ with the convex hypersurface
$\widetilde f(\Gamma)$, and $\widetilde\nu$ is its outward unit
normal.

If $K$ contains a line parallel to a unit vector $v$,
then $K$ is invariant under
translations in the direction of $v$. Thus
$\Gamma$ splits isometrically as $N\times\R$,
and $v$ corresponds to a parallel unit vector field $V$
with $\widetilde SV=0$. Then $SV=0$. So the analogue of
\eqref{eq:gaussformula} for $f$ yields that
$\overline\nabla_X(df(V))=0$ for all tangent vectors $X$ of
$\Gamma$, i.e., $df(V)$ is constant. Hence
$f$ and $\widetilde f$ are cylinders over
hypersurfaces in orthogonal complements of their
respective cylinder directions. In particular, $H$
is constant along the $\R$ factor, and $N$ is complete
and nonflat. Repeating this reduction, we may assume
that $K$ contains no line.

Now suppose, towards a contradiction, that $H$ takes both signs. Then, by
Lemma~\ref{lem:Q} and Proposition~\ref{prop:sign}, $Z$ contains a
nonempty $(1,0)$-set $E$. Fix $x_0\in E$. Since $K$ contains no line,
the directions of the rays in $K$ form a closed convex cone which
contains no line. So there is a linear function $\ell$ on $\R^n$
which is negative on these directions. Then
$K'\coloneqq K\cap\{\ell\geq\ell(x_0)-1\}$ contains no ray, and is
therefore compact. So, for sufficiently small $\varepsilon>0$, the
function $h(x)\coloneqq\ell(x)+\varepsilon|x-x_0|^2$ is less than
$h(x_0)$ on $K\cap\{\ell=\ell(x_0)-1\}$. Consequently the maximum of
$h$ on $E\cap K'$ is attained where $\ell>\ell(x_0)-1$, and is thus
a local maximum of $h$ on $E$. But
$\nabla^2(h|_{\Gamma})=2\varepsilon g$ on $Z$, since
$\widetilde S$ vanishes there. This contradiction completes the proof.
\end{proof}

\section*{Acknowledgement}
The author thanks Matteo Raffaelli and John Stavroulakis for discussions on Alexander's problem. Thanks also to Igor Belegradek for useful comments.
This paper was prepared with the assistance of ChatGPT (OpenAI) and Claude (Anthropic). These tools were used to develop and check arguments, search the literature, and draft and edit the text. The author has verified all AI-assisted content and takes full responsibility for the final manuscript.

\bibliography{references}

\end{document}